\documentclass[10pt]{article}
\usepackage[OT1]{fontenc}

\usepackage[margin=1in]{geometry}
\usepackage{amsmath,amssymb,amsthm}
\usepackage[numbers]{natbib}
\usepackage[hidelinks]{hyperref}
\usepackage[capitalize,nameinlink]{cleveref}

\newtheorem{theorem}{Theorem}[section]
\newtheorem{lemma}[theorem]{Lemma}
\newtheorem{corollary}[theorem]{Corollary}
\numberwithin{equation}{section}
\numberwithin{table}{section}
\crefformat{equation}{\textup{#2(#1)#3}}

\DeclareMathOperator{\diag}{diag}
\DeclareMathOperator{\sgn}{sgn}
\DeclareMathOperator{\tr}{tr}

\newcommand{\papertitle}{Signed precision graphs and diminishing returns of Gaussian measurements}
\title{\papertitle}
\author{Sehej Jain\thanks{Independent Researcher, San Jose, California, United States.
  Corresponding author (\href{mailto:sehej.jain@rutgers.edu}{sehej.jain@rutgers.edu}).
  \href{https://orcid.org/0000-0002-7265-7648}{ORCID 0000-0002-7265-7648}.},
  Agastya Seth\thanks{Independent Researcher, San Jose, California, United States.
  \href{https://orcid.org/0009-0008-9139-4207}{ORCID 0009-0008-9139-4207}.},
  and Yash Tomar\thanks{Independent Researcher, Easton, Maryland, United States.
  \href{https://orcid.org/0009-0000-6521-215X}{ORCID 0009-0000-6521-215X}.}}
\date{}
\hypersetup{pdftitle={\papertitle},pdfauthor={Sehej Jain, Agastya Seth, and Yash Tomar}}

\begin{document}
\maketitle

\begin{abstract}
For a fixed Gaussian precision, we characterize diminishing returns of
unweighted posterior-trace reduction over all finite lists of noisy
coordinate measurements with repetitions. The criterion is that changing
coordinate signs makes every off-diagonal precision entry nonpositive.
If it fails, a finite list with any prescribed common observation precision
exhibits a strict reversal. With one observation per coordinate, even a
nonbalanced precision can give diminishing returns. For noiseless
measurements, the same signing criterion characterizes supermodularity
across every positive definite realization of a signed support. Increasing
diagonals alone can produce a violating realization of each nonbalanced
support. Both converses use a two-endpoint Schur complement. If each
diagonal is at least $1+\delta$ times its absolute off-diagonal row sum
for $\delta>0$, then the submodularity ratio is at least
$\delta/(1+\delta)$ for noisy and exact measurements. The bound allows
repetitions and nonnegative diagonal target weights. For unweighted
trace, a family of increasing dimension approaches the bound. The bound
yields a greedy guarantee even for a nonbalanced precision.
\end{abstract}



\section{Introduction}

Selecting coordinate measurements to reduce posterior variance is a standard
design problem for Gaussian models. The unweighted objective is the reduction
in trace of the posterior covariance, the Bayesian A-optimality criterion in
this setting. For noiseless observations of a coordinate subset, that trace
also equals the nuclear-norm error of a column-selected Nystr\"om
approximation. Problem~4.6 of the Simons workshop report
\cite{simonsworkshop} asks about diminishing returns of this error under
diagonal dominance. Colbrook \cite[Theorem~1.1]{colbrook} resolves that
problem and poses two follow-up questions in Section~7.

For noisy coordinate observations with measurement matrix $I$, Chen and
Wei \cite[Theorem~3]{chenwei} establish supermodularity of the posterior
trace for Stieltjes precisions. Singh et al.\ \cite[Theorem~4]{singh2017}
give sufficient conditions on the prior information and observation
matrices in Kalman scheduling. Kelner et al.\ \cite[Theorem~8]{kelner}
prove target-wise sufficiency for exact observations in attractive
Gaussian models. Adjoining each noisy observation as a Gaussian leaf
yields the weighted sufficiency result for finite lists with repetitions.

Friedland and Gaubert \cite[Theorem~3 and Example~18]{friedlandgaubert}
give the principal inverse-trace guarantee for Stieltjes matrices and
a three-dimensional counterexample for general positive definite
matrices. Atamt\"urk and G\'omez \cite[proof of Proposition~3]{atamturk}
prove entrywise supermodularity for zero-padded principal inverses of
Stieltjes matrices.
Gaussian field and Nystr\"om selection give related results
\cite{ma,mahalanabis,fornacelindsey}. Das and Kempe \cite{daskempe08}
relate conditional suppressors to regression gains, with a connection to
Bayesian A-optimality discussed by Krause, Singh, and Guestrin
\cite{krause08}. Kelner et al.\ \cite[Section~8.1]{kelner} give
diagonally dominant examples where a single-target noiseless reduction
fails diminishing returns and its submodularity ratio approaches zero.
Approximate guarantees in broader design models are developed in
\cite{daskempe18,bian,chamon,harshaw}. Inverse-trace counterexamples also
occur for actuator selection through controllability Gramians
\cite{olshevsky}.

For a fixed precision, sign-switchability is necessary for submodularity
of the \emph{unweighted} reduction on every finite observation list with
repetitions. Our converse constructs a strict violation at any prescribed
common precision. A nonbalanced example satisfies submodularity for every
one-observation-per-coordinate list of common precision.

Colbrook \cite[Propositions~3.4--3.5 and Corollary~5.2]{colbrook} gives
switched Stieltjes sufficiency and classifies the signed supports of order
three for the noiseless error. Sra \cite[Theorem~A.12]{sra} gives a
further strictly diagonally dominant counterexample. Colbrook's first
question in \cite[Section~7]{colbrook} asks which supports give
supermodularity for every positive definite realization. Extending his strict three-vertex
example by Schur-complement edge subdivision gives an existential
counterexample on any nonbalanced support. Our proof gives a stronger
conclusion. Starting from any realization of a nonbalanced support, we
can obtain a violation by increasing diagonal entries alone. A strictly
diagonally dominant starting realization retains that property.

Balance is testable in linear time on the precision graph and certifies
the usual $1-1/e$ greedy guarantee under a cardinality budget
\cite{nemhauser}. For Colbrook's second question, suppose the diagonal
entries are at least $1+\delta$ times their absolute off-diagonal row
sums for some $\delta>0$. We prove that the submodularity ratio is at
least $\delta/(1+\delta)$ for both noisy measurements and the noiseless
Nystr\"om objective. The guarantee is uniform in dimension and
measurement precision. The lower bound combines a standard
inverse-diagonal inequality with the residual-correlation argument of
\cite[Lemma~13]{daskempe18}. The result covers weighted trace and
repeated or exact measurements. In the unweighted case a family of
increasing dimension approaches both the ratio lower bound and the
pair-excess upper bound. These are the optimal dimension-independent
constants.

\section{Definitions and results}

Let $Q\in\mathbb R^{n\times n}$ be symmetric positive definite. Write
$Q[U,U]$ for the principal submatrix on $U\subseteq[n]$. An observation of
coordinate $j$ has the form $X_j+\varepsilon$, where $X$ has precision $Q$
and the independent Gaussian noise has variance $1/h$ for $h>0$. Given total
observation precisions $d\in[0,\infty)^n$, the posterior covariance and weighted
variance reduction are
\[
 C(d)=(Q+\diag(d))^{-1},\qquad
 F_w(d)=\sum_{i=1}^{n}w_i\bigl(C(0)_{ii}-C(d)_{ii}\bigr),
 \qquad w\in[0,\infty)^n .
\]
Diminishing returns means that, for every $d\le d'$ coordinatewise, every $j$,
and every increment $\tau>0$,
\begin{equation}
 F_w(d+\tau e_j)-F_w(d)
 \ \ge\
 F_w(d'+\tau e_j)-F_w(d').
 \label{eq:dr}
\end{equation}
The vector $e_j$ is the $j$th coordinate vector. On a finite observation list,
a set of labeled observations determines $d$ by addition. Observations at
the same coordinate may appear as distinct actions with independent noises.

The signed support has edge $ij$ when $Q_{ij}\ne 0$ and $i\ne j$. We put
$s_{ij}=\sgn(-Q_{ij})$ on that edge. Harary's balance criterion
\cite{harary} equates positivity of every simple cycle's sign product
with signs $S_{ii}\in\{-1,1\}$ satisfying $S_{ii}S_{jj}=s_{ij}$ on every
edge. Equivalently, the diagonal signature $S$ makes $SQS$ Stieltjes,
that is, positive definite with nonpositive off-diagonal entries.
In the convention $\sgn(Q_{ij})$ of \cite{colbrook}, this class is called
antibalanced. Propagating signs along a spanning forest and checking
the remaining edges takes $O(n+m)$ time on an adjacency list with $m$
edges. In the Gaussian model the cycle criterion characterizes signed
MTP$_2$ \cite[Section~5 and Theorem~5.2]{lauritzen}. For centered
Gaussians the absolute-value vector is MTP$_2$ exactly in this class
\cite[Theorem~3.1 and Remark~1.3]{karlinrinott81}, as restated in
\cite[Proposition~5.1]{lauritzen}.

\begin{theorem}[Fixed precision and noisy measurements]\label{thm:noisy}
Fix a symmetric positive definite $Q$ and an arbitrary $h>0$. The following
are equivalent.
\begin{enumerate}
 \item The signing $s$ of $Q$ is balanced.
 \item The unweighted reduction $F_{\mathbf 1}$ satisfies \cref{eq:dr}
       on the nonnegative orthant.
 \item On every finite list of independent precision-$h$ coordinate
       observations, $F_{\mathbf 1}$ is a submodular set function of
       the labeled observations.
 \item Every $F_w$ satisfies \cref{eq:dr} on the nonnegative orthant.
\end{enumerate}
If balance fails, a finite baseline and two further observations at
distinct coordinates give a strict unweighted trace reversal, with
precision $h$ for every observation. The same witness gives a strict
reversal for some single target $w=e_i$.
\end{theorem}

For a set $A$ of noiselessly observed coordinates, put
\[
 E_Q(A)=\tr\bigl(Q[A^c,A^c]^{-1}\bigr),
 \qquad E_Q([n])=0.
\]
In the covariance $K=Q^{-1}$, observing $X_A$ leaves conditional covariance
$K_{A^c A^c}-K_{A^c A}K_{AA}^{-1}K_{A A^c}=Q[A^c,A^c]^{-1}$ on $A^c$.
The residual $K-K_{:A}K_{AA}^{-1}K_{A:}$ has zero rows and columns on $A$ and
this positive definite block on $A^c$. Thus its nuclear norm is $E_Q(A)$,
with the empty selection interpreted as the zero approximation. For a
set function $E$ and distinct $j,k\notin A$, define
\begin{equation}
 \Delta_{j,k} E(A)
   = E(A)-E(A\cup\{j\})-E(A\cup\{k\})+E(A\cup\{j,k\}).
 \label{eq:contrast}
\end{equation}
Supermodularity is equivalent to nonnegative contrasts. A negative contrast
means that the reduction from observing $j$ increases after observing $k$.

\begin{theorem}[Noiseless signed-support guarantee]\label{thm:noiseless}
A symmetric signed off-diagonal support guarantees supermodularity of
$E_Q$ for every positive definite realization $Q$ exactly when the
signing is balanced. If the signing is nonbalanced, then from any
positive definite realization $Q$ one can obtain a strict violation
for $E_{Q+D}$ with a nonnegative diagonal matrix $D$. In particular,
each nonbalanced support admits a strictly diagonally dominant
positive definite realization with a strict violation.
\end{theorem}

Fix a finite list of actions and weights $w$. At a baseline selected
from the list, let $g(\mathcal B)$ denote the additional variance reduction
from a bundle $\mathcal B$ of remaining actions, and let $g_a=g(\{a\})$.
The submodularity ratio is the infimum of
$\sum_{a\in\mathcal B}g_a/g(\mathcal B)$ over baselines and bundles in
the list with $g(\mathcal B)>0$. For two actions with
$g_a+g_b>0$, their positive relative excess is
\[
 \frac{(g(\{a,b\})-g_a-g_b)_+}{g_a+g_b},
 \qquad (x)_+=\max\{x,0\}.
\]

\begin{theorem}[Relative diagonal-dominance margin]\label{thm:margin}
Suppose
\begin{equation}
 Q_{ii}\ge (1+\delta)\sum_{j\ne i}|Q_{ij}|
 \quad (1\le i\le n),\qquad \delta>0.
 \label{eq:margin}
\end{equation}
For any $w\ge0$ and any finite list of coordinate measurements with
independent noises of arbitrary nonnegative variances, the submodularity
ratio is at least $\gamma_\delta=\delta/(1+\delta)$. The list may include
repeated and exact observations. The positive relative excess of a pair
is at most $1/\delta$. For unweighted trace reduction the inequalities
are strict when their denominators are positive. For each fixed
$\delta>0$, an unweighted family of increasing dimension approaches
both constants for exact observations and at any fixed common positive
precision. The constants are therefore optimal as dimension-independent
bounds.
\end{theorem}

\section{Proofs}

\subsection{Sufficiency of balance}

\begin{proof}
The switched loaded precision is $Q_d=SQS+\diag(d)$. Choose
$\beta\ge\lambda_{\max}(Q_d)$. Then $N_d=\beta I-Q_d$ is entrywise
nonnegative and has spectral radius less than $\beta$. The Neumann
expansion of $Q_d^{-1}$ in powers of $N_d/\beta$ shows that $Q_d^{-1}$
is entrywise nonnegative. Thus, for the original $C(d)$,
every product $C_{ij}C_{ik}C_{jk}$ is nonnegative, since it is invariant
under $C\mapsto SCS$.

Differentiating the inverse with respect to diagonal loads gives
\begin{equation}
 \partial_j(-C_{ii})=C_{ij}^{\,2},\qquad
 \partial_k\partial_j(-C_{ii})=-2C_{ij}C_{ik}C_{jk}.
 \label{eq:derivatives}
\end{equation}
This includes $k=j$, for which the second derivative is
$-2C_{ij}^{\,2}C_{jj}$. Multiplying by the nonnegative weights and summing
shows that $\partial_jF_w$ is nonincreasing under a coordinatewise increase
in $d$. Apply this to the baselines $d+t e_j$ and $d'+t e_j$ for
$0\le t\le \tau$, and integrate to obtain \cref{eq:dr}. In particular, \cref{eq:dr} holds on
each precision-$h$ list.

For noiseless sufficiency, apply the resulting set inequality to
$G_t(A)=\tr C(t\mathbf{1}_A)$ for equal finite measurement precision $t>0$.
The reduction $F_{\mathbf 1}(t\mathbf 1_A)$ is submodular, so $G_t$ is
supermodular. For $A\ne\varnothing$, block inversion as $t\to\infty$ shows
that the conditional block on $A^c$ tends to $Q[A^c,A^c]^{-1}$, and all
entries involving $A$ tend to zero. The empty set is constant in $t$ and
the full set has zero limiting trace. Hence $G_t(A)\to E_Q(A)$ for every
$A$, and its four-point inequalities pass to the limit. This proves
sufficiency in \cref{thm:noisy,thm:noiseless}.
\end{proof}

\subsection{The cycle calculation}

Both converses use a shortest negative simple cycle $\Gamma$ in the
support of $Q$. This cycle is chordless. A chord would split the cycle
into two shorter cycles whose sign products multiply to the original
negative product, so one would be negative. The same reduction appears
in \cite[Theorem~2]{griffiths}. Choose an edge $jk$ of $\Gamma$, put
$J=\{j,k\}$, and let
$U=\Gamma\setminus J$ and $W=[n]\setminus\Gamma$. The vertices $U$ form
a path, possibly of one vertex. Conditioning on $W$ leaves the precision
$Q[\Gamma,\Gamma]$.

For a common path load $T$, use the blocks
\[
\begin{aligned}
 V&=Q[U,J], & Q_U&=Q[U,U]+TI,\\
 P&=Q[J,J]-V^{\mathsf T}Q_U^{-1}V, & M&=I+V^{\mathsf T}Q_U^{-2}V .
\end{aligned}
\]
Write $p=P_{jk}$, $z=M_{jk}$, $u=M_{jj}$, $v=M_{kk}$, and $q=Q_{jk}$.

\begin{lemma}[Adjacent endpoints of a negative cycle]\label{lem:cycle}
For this cycle and edge and any prescribed $h>0$, there are loads $T$ on
$U$ and $t$ on $j,k$, each a nonnegative integer multiple of $h$, such
that $pz>0$ and
\begin{equation}
 P_{jj}+t>2|p|u/|z|,\qquad P_{kk}+t>2|p|v/|z|.
 \label{eq:endpoint-load}
\end{equation}
With $a=P_{jj}+t+x$ and $b=P_{kk}+t+y$, the trace of the conditional
covariance after additional loads $x,y\ge0$ at $j,k$ is
\begin{equation}
 \tr C_\Gamma(x,y)=\tr Q_U^{-1}+\frac{ub+va-2pz}{ab-p^2}.
 \label{eq:cycle-trace}
\end{equation}
\end{lemma}

\begin{proof}
The columns of $V$ are supported at the two path endpoints, which
coincide for a one-vertex path. A signature makes the path a connected
Stieltjes precision. Its inverse in the switched coordinates is
strictly positive, since the Neumann series includes a positive term
from each connecting path. The squared inverse is also strictly
positive. Returning to the original signs, the sign of $z$ is the
product of the signs $s$ along the complementary $j$--$k$ path,
including the edges incident to $j$ and $k$. This gives
$\sgn(z)=-s_{jk}=\sgn(q)$.

If
\begin{equation}
 T\ \ge\ \frac{\|V_{:j}\|_2\,\|V_{:k}\|_2}{|q|},
 \label{eq:path-load}
\end{equation}
then $p$ has the sign of $q$. Indeed, $p=q-V_{:j}^{\mathsf T}Q_U^{-1}V_{:k}$
and the bound on $T$ is positive because both endpoint columns of $V$
are nonzero. Since $\lambda_{\min}(Q_U)>T$, we have
\[
 |V_{:j}^{\mathsf T}Q_U^{-1}V_{:k}|
 \le \frac{\|V_{:j}\|_2\|V_{:k}\|_2}{\lambda_{\min}(Q_U)}
 <\frac{\|V_{:j}\|_2\|V_{:k}\|_2}{T}\le|q| .
\]
Thus $pz>0$.
Choose $T$ on the prescribed grid and then choose $t$ on the same
grid satisfying \cref{eq:endpoint-load}.

Put $B=(P+\diag(t+x,t+y))^{-1}$. Block inversion gives
\[
 C_\Gamma(x,y)=
 \begin{pmatrix}
 B & -BV^{\mathsf T}Q_U^{-1}\\
 -Q_U^{-1}VB & Q_U^{-1}+Q_U^{-1}VBV^{\mathsf T}Q_U^{-1}
 \end{pmatrix}.
\]
Its trace is $\tr Q_U^{-1}+\tr(MB)$. Expanding the two-by-two
inverse gives \cref{eq:cycle-trace}. The denominator $ab-p^2$ is
positive because $P+\diag(t+x,t+y)$ is positive definite.
\end{proof}

\subsection{The two converses}

\begin{proof}[Converse and equivalences in \cref{thm:noisy}]
Choose $T,t$ from \cref{lem:cycle}. Differentiate \cref{eq:cycle-trace}.
\begin{equation}
 \partial_y\partial_x\tr C_\Gamma
 = 2(C_\Gamma)_{jk}(C_\Gamma^2)_{jk}
 =-\frac{2p\{z(ab+p^2)-p(ub+va)\}}{(ab-p^2)^3}.
 \label{eq:mixed-trace}
\end{equation}
Here the first equality follows by summing \cref{eq:derivatives}. The
bounds \cref{eq:endpoint-load} imply $|pz|ab>p^2(ub+va)$ for all
$x,y\ge0$. Since $pz>0$, the derivative is strictly negative. The
four-point trace contrast on the cycle for adding precision $h$ at
$j$ and $k$ is
\begin{align*}
 \Delta_\Gamma
 &=\tr C_\Gamma(0,0)-\tr C_\Gamma(h,0)
   -\tr C_\Gamma(0,h)+\tr C_\Gamma(h,h)\\
 &=\int_0^h\int_0^h \partial_y\partial_x\tr C_\Gamma(x,y)\,dy\,dx <0.
\end{align*}
If $W$ is empty, set $L=0$ and use this contrast. Otherwise put a
common finite load $L$ on the exterior. Let $G_{xy}$ denote the loaded
cycle precision and $N=Q[\Gamma,W]$. The Schur complement
$\Xi_{xy}=Q[W,W]-N^{\mathsf T}G_{xy}^{-1}N$ is positive definite, as the
full precision with $L=0$ is positive definite. The difference of full
and cycle traces at a corner has the bound
\begin{align*}
 e_{xy}(L)
 &=\tr\!\left[(I+N^{\mathsf T}G_{xy}^{-2}N)(\Xi_{xy}+LI)^{-1}\right]\\
 &\le \frac{|W|+\|G_{xy}^{-1}N\|_F^2}{L},\qquad e_{xy}(L)\ge0 .
\end{align*}
The full trace contrast is therefore
\[
 \Delta_{\rm full}
 = \Delta_\Gamma+e_{00}(L)-e_{h0}(L)-e_{0h}(L)+e_{hh}(L)
 \le \Delta_\Gamma+e_{00}(L)+e_{hh}(L).
\]
To keep this negative, it suffices to choose a multiple of $h$ satisfying
\begin{equation}
 L>\frac{2|W|+\|G_{00}^{-1}N\|_F^2+\|G_{hh}^{-1}N\|_F^2}
             {-\Delta_\Gamma}.
 \label{eq:exterior-load}
\end{equation}
These loads use $(|U|T+2t+|W|L)/h$ baseline observations, followed by
two extra labeled actions. The bound depends on the entries of $Q$.
Testing the strict contrast directly can substantially reduce the
required exterior load.

The negative full trace contrast says that the gain from observing $j$
increases after observing $k$. It is a sum of contrasts for individual
coordinate variances, so at least one target gives a strict reversal
on the same actions. This gives $3\Rightarrow1$ in \cref{thm:noisy}.
Balanced sufficiency gives $1\Rightarrow4$. Taking $w=\mathbf 1$
gives $4\Rightarrow2$, and restricting to a labeled precision-$h$
list gives $2\Rightarrow3$.
\end{proof}

\begin{proof}[Converse in \cref{thm:noiseless}]
Choose $T,t$ as in \cref{lem:cycle} and insert them on the diagonal of
$Q$ to form $\widetilde Q$. Keep the exterior $W$ as the exact
observations at the base set. With $a=P_{jj}+t$ and $b=P_{kk}+t$,
sending $x$ or $y$ to infinity in \cref{eq:cycle-trace} gives the
three other exact conditional traces. Apart from the common term
$\tr Q_U^{-1}$, they are $v/b$, $u/a$, and $0$, respectively. Thus
\[
 \Delta_{j,k}E_{\widetilde Q}(W)
   = \frac{p^2(u/a+v/b)-2pz}{ab-p^2} < 0 ,
\]
where the strictness follows from \cref{eq:endpoint-load} and $pz>0$.
For a one-vertex path at $T=t=0$, the formula for the contrast is
Colbrook's three-by-three formula \cite[Proposition~5.1, eq.~(5.2)]{colbrook}.
With $p,z>0$, his sign condition (5.4) is
$p(u/a+v/b)<2z$. The stronger endpoint bounds in \cref{eq:endpoint-load}
also control the finite noisy increments.
The diagonal additions preserve all edge signs and zeros, as well as
strict diagonal dominance whenever it holds for $Q$. Any signed
support has a positive definite strictly diagonally dominant
realization, by choosing the diagonals larger than the absolute
off-diagonal row sums. This proves \cref{thm:noiseless}.
\end{proof}

Colbrook's strict example \cite[Proposition~4.3]{colbrook} also yields
the existence statement in arbitrary dimension by edge subdivision.
The supplement gives the lift, which preserves the old Schur complement
at all four noiseless corners. The diagonal-increase proof applies to
prescribed off-diagonal magnitudes.

\subsection{The relative-margin bound}

\begin{proof}[Proof of \cref{thm:margin}]
Exact conditioning restricts the precision to a principal submatrix,
and noisy conditioning adds a nonnegative diagonal. Both operations
preserve \cref{eq:margin}. Let $\widehat Q$ be the resulting precision on
the coordinates with positive conditional variance, $\widehat D$ its
diagonal matrix, and $H=\widehat D^{-1/2}\widehat Q\widehat D^{-1/2}$.
Put $\alpha=(1+\delta)^{-1}$. The matrix $H$ has diagonal one.
It is similar to $\widehat D^{-1}\widehat Q$, whose Gershgorin discs
give $\operatorname{spec}(H)\subset[1-\alpha,1+\alpha]$.
This normalization is standard in walk-summability
\cite[Section~3.1]{malioutov}. On the spectral interval
$x^{-1}\le (2-x)/(1-\alpha^2)$. Taking the diagonal of the
corresponding matrix inequality gives the Kantorovich bound
$(H^{-1})_{ii}\le (1-\alpha^2)^{-1}$
\cite[supplement, eq.~(28)]{dasarathy}. Also
$H^{-1}\succeq (1+\alpha)^{-1}I$. Congruence by $\widehat D^{-1/2}$
therefore gives $C\succeq\gamma_\delta\diag(C)$ for $C=\widehat Q^{-1}$,
where $\diag(C)$ denotes the diagonal matrix with the diagonal of $C$.

First take a bundle of actions on distinct remaining coordinates.
Let $Y$ collect their measurements, $K_Y$ be their covariance conditional
on the baseline, and $D_Y=\diag(K_Y)$. The measurement correlation matrix
is $R=D_Y^{-1/2}K_YD_Y^{-1/2}$. For the state vector restricted to the
remaining coordinates, set
$Z=\diag(w)^{1/2}\operatorname{Cov}(X,Y\mid\text{baseline})D_Y^{-1/2}$
with the corresponding restricted weights. Gaussian conditioning gives
\begin{equation}
 g(\mathcal B)=\tr(R^{-1}Z^{\mathsf T}Z),\qquad
 \sum_{a\in\mathcal B}g_a=\tr(Z^{\mathsf T}Z).
 \label{eq:gain-identity}
\end{equation}
The ratio is therefore at least $\lambda_{\min}(R)$
\cite[Lemma~13]{daskempe18}. Song \cite[proof of Theorem~8]{song} gives
the corresponding matrix gain comparison in kernel subset selection.
Here $K_Y$ is a principal block of $C$
plus a nonnegative diagonal of noise variances. It follows that
$K_Y\succeq\gamma_\delta D_Y$ and $R\succeq\gamma_\delta I$, including
for exact actions. Actions at coordinates already observed exactly have
zero gain and can be omitted.

For repeated actions, group the observations of each coordinate into
one action whose precision is their sum, with exact observation
interpreted as infinite precision. This preserves the joint gain.
At a fixed baseline, the gain of a precision-$t$ action on coordinate
$i$ is
$t\|\diag(w)^{1/2}C_{:i}\|_2^2/(1+t C_{ii})$.
This is concave and zero at $t=0$, so summing the original singleton
gains dominates the sum for the grouped actions. The inequality also
holds when a group contains an exact observation, since its gain already
equals the grouped gain. For a pair, the ratio bound then gives
$g(\{a,b\})/(g_a+g_b)-1\le \gamma_\delta^{-1}-1=1/\delta$.

For unweighted trace, the cross-covariance for the grouped actions is
a set of distinct columns of the invertible $C$, so $Z^{\mathsf T}Z$
is positive definite. Since $R$ has unit diagonal and $\gamma_\delta<1$,
$I-\gamma_\delta R^{-1}$ is positive semidefinite and nonzero.
Its trace product with $Z^{\mathsf T}Z$ is strictly positive, which
gives strictness also for the original bundle.

For sharpness use two endpoints joined by a precision entry $q_m=m^2$
and joined to each of $m$ other coordinates by unit precision entries.
The hidden block is $cI$ with $c=2(1+\delta)$, and each endpoint
diagonal is $(1+\delta)(q_m+m)$. Every row has relative margin
$\delta$. The endpoint Schur complement has off-diagonal
$p_m=q_m-m/c$ and diagonal $a_m=(1+\delta)(q_m+m)-m/c$.
The same block trace calculation as in \cref{eq:cycle-trace} gives an
endpoint trace weight with off-diagonal $z_m=m/c^2$ and diagonal $1+z_m$.
Put $r_m=a_m/p_m$ and $\kappa_m=z_m/(1+z_m)$. For noiseless
observations from the empty base, the joint gain and the two equal
singleton gains give signed relative excess
\[
 \frac{\kappa_m r_m-1}{r_m^2-2\kappa_m r_m+1}
 \longrightarrow \frac{1}{\delta},
 \qquad m\longrightarrow\infty.
\]
Indeed $r_m\to 1+\delta$ and $\kappa_m\to1$. The singleton-to-joint ratio
therefore tends to $\gamma_\delta$. At a fixed finite common precision
$h$, scaling the entire precision by $\varepsilon>0$ preserves its
relative margin and gives the same gain ratios as precision
$h/\varepsilon$ in the original model. Take $\varepsilon\to0$ for each
fixed $m$ to recover the noiseless ratios.
\end{proof}

Consequently, greedy achieves at least a fraction
$1-\exp(-\gamma_\delta)$ of the optimal reduction under a cardinality
budget \cite{daskempe18}. For the shifted precisions
$Q=L_0+\mu_0 I$ in \cite{colbrook}, with $L_0$ weakly diagonally
dominant and shift $\mu_0>0$, one can use
$\delta=\mu_0/\max_i\sum_{j\ne i}|(L_0)_{ij}|$ when the maximum is
positive. If $L_0$ is diagonal, the noiseless and one-per-coordinate
reductions are modular, and repeated measurements have diminishing
returns. As the relative margin is allowed to tend to zero, the same
sharpness family shows that strict diagonal dominance alone provides
no positive dimension-independent lower bound on the submodularity
ratio. For this family with $\delta=1$, the joint gain first exceeds
the singleton sum at $m=14$. The relative excess first exceeds one-half
of $1/\delta$ at $m=114$ and nine-tenths at $m=900$.

\section{Quantitative behavior of finite designs}

\subsection{One observation per coordinate}

Let $Q=\lambda I+\mu\mathbf 1\mathbf 1^{\mathsf T}$ for $\lambda,\mu>0$
and $n\ge3$. Every triangle has negative sign product in the convention
of \cref{thm:noisy}. Take one precision-$h$ action per coordinate, and
write $q_0=1/\lambda$, $q_h=1/(\lambda+h)$, and $x_m=(n-m)q_0+mq_h$
for $m$ observed coordinates. A rank-one inverse update gives the
posterior trace
\[
 x_m-\frac{\mu[(q_0+q_h)x_m-nq_0q_h]}{1+\mu x_m}
 =x_m-q_0-q_h+\frac{q_0+q_h+\mu nq_0q_h}{1+\mu x_m}.
\]
Here the two values $q_0,q_h$ of the diagonal inverse satisfy
$y^2=(q_0+q_h)y-q_0q_h$. The displayed function is convex in $m$ and
therefore the trace is supermodular on this list. Its noiseless limit
$q_h=0$ also gives supermodularity for this fixed $Q$.

For $n=3$, $\lambda=2$ and $\mu=1$, a repeated-observation
witness follows directly from $T=0$, which gives $p=2/3$, $z=1/9$,
$u=v=10/9$, and $P_{jj}=P_{kk}=8/3$. The general sufficient bound
\cref{eq:path-load} gives $T\ge1$ for this matrix. For the direct
choice $T=0$, the smallest integer satisfying \cref{eq:endpoint-load}
is $t=11$. At baseline $(11,11,0)$ two unit-precision actions at
$1,2$ give contrast $-1/4499950\approx-2.2\cdot10^{-7}$, with the
two marginal gains near $5.5\cdot10^{-3}$.

An exact search finds that $21$ unit-precision baseline observations
are necessary for any reversal on this triangle. The baseline
$(9,12,0)$ attains this minimum with contrast $-343/5780941056$.
Over arbitrary nonnegative real baseline loads and equal precision for
the two added actions, the supremum of the positive pair excess relative
to the sum of the singleton gains is $(10/\sqrt{99}-1)/2$, about
$0.252\%$. The supremum is approached as the precision of the two added
actions tends to infinity. The supplement proves the bound and gives
an exact example of how conservative the sufficient exterior load
can be.

\subsection{Finite-noise comparison}

At common precision $h$, the submodularity ratio is also at least
$(1+\eta)^{-1}$, where $\eta=h\max_i(Q^{-1})_{ii}$ over eligible
coordinates. This coordinate refinement of the prior-variance estimate
in \cite[Claim~10]{harshaw} applies to any positive definite $Q$ and
improves the margin bound when $\eta<1/\delta$. It also follows from
the regularized covariance estimate of Song \cite[discussion after
eq.~(35)]{song}. For a pair with conditional correlation
$\rho$, its positive relative excess is at most $|\rho|/(1-|\rho|)$.
The supplement derives both bounds, gives the sharp three-coordinate
example, and shows that greedy can capture an arbitrarily small fraction
of the optimal reduction on a restricted three-action list.

\section{Gaussian squares and scalar loads}

For a centered Gaussian vector $X$ of precision $Q$, define
\[
 \Phi(d)=-\log\mathbb E\exp\!\left(-\tfrac12\sum_i d_iX_i^2\right)
        =\tfrac12\{\log\det(Q+\diag d)-\log\det Q\}.
\]
Griffiths obtains the cycle criterion from log generating-function
coefficients of degrees up to the cycle lengths
\cite[Theorems~1--2 and eq.~(2.4)]{griffiths}. Bapat identifies this class
with precisions that switch to an $M$-matrix \cite[Theorem~1]{bapat}.

\begin{corollary}[Third-derivative criterion for Gaussian squares]\label{cor:gaussian}
The vector of squares of $X$ is infinitely divisible if and only if,
for every $j,k$ and $d\ge0$,
\[
 \sum_i\partial_i\partial_j\partial_k\Phi(d)\ge0.
\]
Equivalently, each individual third partial is nonnegative throughout
the orthant.
\end{corollary}

\begin{proof}
By $\partial_i\Phi=C_{ii}/2$ and \cref{eq:derivatives}, the individual
third partial is $C_{ij}C_{ik}C_{jk}$ and its sum is
$-\partial_j\partial_k F_{\mathbf 1}/2$. Balance gives nonnegative
individual products. Conversely the nonnegative sums imply diminishing
returns by integrating, so \cref{thm:noisy} gives balance. Bapat's
criterion identifies this class with infinite divisibility.
\end{proof}

At scalar loads $d=\alpha\mathbf 1$, put $G_\alpha=(Q+\alpha I)^{-1}$.
Griffiths's expansion uses $\alpha G_\alpha=I-(I+\alpha Q^{-1})^{-1}$
and products around simple cycles of all lengths
\cite[eqs.~(2.4)--(2.5)]{griffiths}. Those products include the
four-cycle used below.

For $Z\sim N(0,G_\alpha)$ the sign expectation
$\mathbb E[\sgn(Z_j)\sgn(Z_k)]$ has the sign of $(G_\alpha)_{jk}$.
Its product with $(G_\alpha^2)_{jk}$ in (2.11) of Eisenbaum's
\href{https://arxiv.org/pdf/1402.6160v1#page=7}{IMS electronic reprint}
\cite{eisenbaum} has the sign of the summed third partials at this load.
The reprint uses diagonal rescalings and displays the individual
triple-product condition in (2.14) and covariance switchability in
(2.15). The erratum identifies errors in (2.2) and in the choice of
test function for (2.6)--(2.7), and declares Theorem~1.1 false
\cite{eisenbaumerratum}. Positive association of Gaussian squares can
hold without infinite divisibility \cite[Theorem~1]{finnerrotters}.

If some row of $G_\alpha$ has no off-diagonal zeros, (2.14) implies
(2.15) by the sign choice in
\cite[Remark~3.2(b)]{karlinrinott81}.
Take $Q=3I-B$ for the symmetric signed adjacency $B$ with
$B_{12}=B_{23}=B_{34}=1$ and $B_{14}=-1$. Since $B^2=2I$,
$Q\succ0$ and $G_\alpha=((3+\alpha)I+B)/((3+\alpha)^2-2)$.
Distinct-index triple products vanish on this cycle, and $G_\alpha^2$
is a positive combination of $I$ and $B$. Thus (2.11) and (2.14) hold
along this fixed precision's scalar ray. The four nonzero covariance
edges have a negative sign product, so (2.15) fails despite (2.14).
The supplement gives a heterogeneous violation and a finite-step
single-target reversal from zero load.

\section*{Declarations}

\noindent\textbf{AI disclosure.}
Generative AI tools (OpenAI Codex and ChatGPT, and Anthropic Claude)
assisted with research exploration, literature searches and citation checks,
development and checking of theorem statements and proofs, writing and
testing the exact-arithmetic verification code, manuscript drafting, and
private pre-submission review. The authors assume responsibility for all
content.

\medskip
\noindent\textbf{Code availability.}
The exact-arithmetic verification scripts, replay instructions, and
reference checksums are available at
\url{https://github.com/sehejjain/signed-precision-returns}.

\bibliographystyle{plainnat}
\bibliography{references}

@article{atamturk,
  author = {Atamt{\"u}rk, Alper and G{\'o}mez, Andr{\'e}s},
  title = {Strong Formulations for Quadratic Optimization with {$M$}-Matrices
           and Indicator Variables},
  journal = {Math. Program.},
  year = {2018},
  volume = {170},
  pages = {141--176},
  doi = {10.1007/s10107-018-1301-5}
}

@misc{song,
  author = {Song, Yuha},
  title = {Label Geometry and Certified Kernel Subset Refitting},
  year = {2026},
  howpublished = {arXiv:2611.36782v1},
  url = {https://arxiv.org/abs/2611.36782v1}
}

@misc{sra,
  author = {Sra, Suvrit},
  title = {{GPT}, the Counterexample Machine},
  year = {2026},
  howpublished = {arXiv:2608.29595v1},
  url = {https://arxiv.org/abs/2608.29595v1}
}

@article{chamon,
  author = {Chamon, Luiz F. O. and Pappas, George J. and Ribeiro, Alejandro},
  title = {Approximate Supermodularity of {Kalman} Filter Sensor Selection},
  journal = {IEEE Trans. Automat. Control},
  year = {2021},
  volume = {66},
  number = {1},
  pages = {49--63},
  doi = {10.1109/TAC.2020.2973774}
}

@inproceedings{chenwei,
  author = {Chen, Pin-Yu and Wei, Dennis},
  title = {On the Supermodularity of Active Graph-Based Semi-Supervised Learning
           with {Stieltjes} Matrix Regularization},
  booktitle = {2018 IEEE International Conference on Acoustics, Speech and
               Signal Processing (ICASSP)},
  year = {2018},
  pages = {2801--2805},
  doi = {10.1109/ICASSP.2018.8462232}
}

@misc{colbrook,
  author = {Colbrook, Matthew J.},
  title = {{Nystr{\"o}m} Error Beyond {$M$}-Matrices: A Minimal Diagonally
           Dominant Obstruction},
  year = {2026},
  howpublished = {arXiv:2607.19282v1},
  url = {https://arxiv.org/pdf/2607.19282v1}
}

@article{eisenbaum,
  author = {Eisenbaum, Nathalie},
  title = {Characterization of Positively Correlated Squared {Gaussian} Processes},
  journal = {Ann. Probab.},
  year = {2014},
  volume = {42},
  number = {2},
  pages = {559--575},
  doi = {10.1214/12-AOP807}
}

@article{eisenbaumerratum,
  author = {Eisenbaum, Nathalie},
  title = {Erratum to \textquotedblleft{}Characterization of Positively Correlated
           Squared {Gaussian} Processes\textquotedblright{}},
  journal = {Ann. Probab.},
  year = {2022},
  volume = {50},
  number = {4},
  pages = {1674},
  doi = {10.1214/21-AOP1561}
}

@article{finnerrotters,
  author = {Finner, Helmut and Roters, Markus},
  title = {On Positive Association of Absolute-Valued and Squared Multivariate
           {Gaussians} beyond {MTP2}},
  journal = {J. Multivariate Anal.},
  year = {2024},
  volume = {202},
  pages = {105295},
  doi = {10.1016/j.jmva.2024.105295}
}

@misc{fornacelindsey,
  author = {Fornace, Mark and Lindsey, Michael},
  title = {Column and Row Subset Selection Using Nuclear Scores: Algorithms
           and Theory for {Nystr{\"o}m} Approximation, {CUR} Decomposition,
           and Graph {Laplacian} Reduction},
  year = {2024},
  howpublished = {arXiv:2407.01698v2},
  url = {https://arxiv.org/abs/2407.01698v2}
}

@article{friedlandgaubert,
  author = {Friedland, Shmuel and Gaubert, St{\'e}phane},
  title = {Submodular Spectral Functions of Principal Submatrices of a
           {Hermitian} Matrix, Extensions and Applications},
  journal = {Linear Algebra Appl.},
  year = {2013},
  volume = {438},
  number = {10},
  pages = {3872--3884},
  doi = {10.1016/j.laa.2011.11.021}
}

@article{lauritzen,
  author = {Lauritzen, Steffen and Uhler, Caroline and Zwiernik, Piotr},
  title = {Maximum Likelihood Estimation in {Gaussian} Models under Total Positivity},
  journal = {Ann. Statist.},
  year = {2019},
  volume = {47},
  number = {4},
  pages = {1835--1863},
  doi = {10.1214/17-AOS1668}
}

@misc{ma,
  author = {Ma, Yifei and Garnett, Roman and Schneider, Jeff},
  title = {Submodularity in Batch Active Learning and Survey Problems on
           {Gaussian} Random Fields},
  year = {2012},
  howpublished = {arXiv:1209.3694},
  url = {https://arxiv.org/abs/1209.3694}
}

@article{malioutov,
  author = {Malioutov, Dmitry M. and Johnson, Jason K. and Willsky, Alan S.},
  title = {Walk-Sums and Belief Propagation in {Gaussian} Graphical Models},
  journal = {J. Mach. Learn. Res.},
  year = {2006},
  volume = {7},
  pages = {2031--2064},
  url = {https://jmlr.org/papers/v7/malioutov06a.html}
}

@misc{mahalanabis,
  author = {Mahalanabis, Satyaki and {\v{S}}tefankovi{\v{c}}, Daniel},
  title = {Subset Selection for {Gaussian} {Markov} Random Fields},
  year = {2012},
  howpublished = {arXiv:1209.5991},
  url = {https://arxiv.org/abs/1209.5991}
}

@article{bapat,
  author = {Bapat, Ravindra B.},
  title = {Infinite Divisibility of Multivariate Gamma Distributions and {$M$}-Matrices},
  journal = {Sankhy{\=a} Ser. A},
  year = {1989},
  volume = {51},
  number = {1},
  pages = {73--78},
  url = {https://www.jstor.org/stable/25050724}
}

@inproceedings{bian,
  author = {Bian, Andrew An and Buhmann, Joachim M. and Krause, Andreas and
            Tschiatschek, Sebastian},
  title = {Guarantees for Greedy Maximization of Non-submodular Functions
           with Applications},
  booktitle = {Proceedings of the 34th International Conference on Machine Learning},
  series = {Proc. Mach. Learn. Res.},
  volume = {70},
  year = {2017},
  pages = {498--507},
  url = {https://proceedings.mlr.press/v70/bian17a.html}
}

@inproceedings{dasarathy,
  author = {Dasarathy, Gautam and Singh, Aarti and Balcan, Maria-Florina
            and Park, Jong H.},
  title = {Active Learning Algorithms for Graphical Model Selection},
  booktitle = {Proceedings of the 19th International Conference on
               Artificial Intelligence and Statistics},
  series = {Proc. Mach. Learn. Res.},
  volume = {51},
  year = {2016},
  pages = {1356--1364},
  url = {https://proceedings.mlr.press/v51/dasarathy16.html}
}

@inproceedings{daskempe08,
  author = {Das, Abhimanyu and Kempe, David},
  title = {Algorithms for Subset Selection in Linear Regression},
  booktitle = {Proceedings of the 40th Annual ACM Symposium on Theory of Computing},
  year = {2008},
  pages = {45--54},
  url = {https://david-kempe.com/publications/regression.pdf}
}

@article{griffiths,
  author = {Griffiths, Robert C.},
  title = {Characterization of Infinitely Divisible Multivariate Gamma Distributions},
  journal = {J. Multivariate Anal.},
  year = {1984},
  volume = {15},
  pages = {13--20},
  doi = {10.1016/0047-259X(84)90064-2}
}

@article{harary,
  author = {Harary, Frank},
  title = {On the Notion of Balance of a Signed Graph},
  journal = {Michigan Math. J.},
  year = {1953},
  volume = {2},
  number = {2},
  pages = {143--146},
  doi = {10.1307/mmj/1028989917}
}

@article{krause08,
  author = {Krause, Andreas and Singh, Ajit and Guestrin, Carlos},
  title = {Near-Optimal Sensor Placements in {Gaussian} Processes:
           Theory, Efficient Algorithms and Empirical Studies},
  journal = {J. Mach. Learn. Res.},
  year = {2008},
  volume = {9},
  pages = {235--284},
  url = {https://www.jmlr.org/papers/v9/krause08a.html}
}

@article{nemhauser,
  author = {Nemhauser, George L. and Wolsey, Laurence A. and Fisher, Marshall L.},
  title = {An Analysis of Approximations for Maximizing Submodular Set Functions---{I}},
  journal = {Math. Program.},
  year = {1978},
  volume = {14},
  pages = {265--294},
  doi = {10.1007/BF01588971}
}

@misc{olshevsky,
  author = {Olshevsky, Alex},
  title = {On (Non)Supermodularity of Average Control Energy},
  year = {2016},
  howpublished = {arXiv:1609.08706},
  url = {https://arxiv.org/abs/1609.08706}
}

@inproceedings{singh2017,
  author = {Singh, Prince and Chen, Min and Carlone, Luca and Karaman, Sertac
            and Frazzoli, Emilio and Hsu, David},
  title = {Supermodular Mean Squared Error Minimization for Sensor Scheduling
           in Optimal {Kalman} Filtering},
  booktitle = {2017 American Control Conference},
  year = {2017},
  pages = {5787--5794},
  doi = {10.23919/ACC.2017.7963857}
}

@article{karlinrinott81,
  author = {Karlin, Samuel and Rinott, Yosef},
  title = {Total Positivity Properties of Absolute Value Multinormal Variables
           with Applications to Confidence Interval Estimates and Related
           Probabilistic Inequalities},
  journal = {Ann. Statist.},
  year = {1981},
  volume = {9},
  number = {5},
  pages = {1035--1049},
  doi = {10.1214/aos/1176345583}
}

@article{daskempe18,
  author = {Das, Abhimanyu and Kempe, David},
  title = {Approximate Submodularity and Its Applications: Subset Selection,
           Sparse Approximation and Dictionary Selection},
  journal = {J. Mach. Learn. Res.},
  year = {2018},
  volume = {19},
  number = {3},
  pages = {1--34},
  url = {https://jmlr.org/papers/v19/16-534.html}
}

@inproceedings{harshaw,
  author = {Harshaw, Christopher and Feldman, Moran and Ward, Justin and
            Karbasi, Amin},
  title = {Submodular Maximization Beyond Non-negativity: Guarantees,
           Fast Algorithms, and Applications},
  booktitle = {Proceedings of the 36th International Conference on Machine
               Learning},
  series = {Proc. Mach. Learn. Res.},
  volume = {97},
  year = {2019},
  pages = {2634--2643},
  url = {https://proceedings.mlr.press/v97/harshaw19a.html}
}

@misc{kelner,
  author = {Kelner, Jonathan and Koehler, Frederic and Meka, Raghu and Moitra, Ankur},
  title = {Learning Some Popular {Gaussian} Graphical Models without Condition Number Bounds},
  year = {2019},
  howpublished = {arXiv:1905.01282v3},
  url = {https://arxiv.org/abs/1905.01282v3}
}

@misc{simonsworkshop,
  author = {Amsel, Noah and Baumann, Yves and Beckman, Paul and B{\"u}rgisser, Peter
            and Cama{\~n}o, Chris and Chen, Tyler and Chow, Edmond and Damle, Anil
            and Derezinski, Michal and Embree, Mark and Epperly, Ethan N.
            and Falgout, Robert and Fornace, Mark and Greenbaum, Anne and Greif, Chen
            and Halikias, Diana and Huang, Zhen and Jarlebring, Elias and Koutis, Yiannis
            and Kressner, Daniel and Kyng, Rasmus and Liesen, J{\"o}rg and Lok, Jackie
            and Meyer, Raphael A. and Nakatsukasa, Yuji and Pearce, Kate and Peng, Richard
            and Persson, David and Rebrova, Eliza and Schneider, Ryan and Shah, Rikhav
            and Solomonik, Edgar and Srivastava, Nikhil and Townsend, Alex and Webber, Robert J.
            and Williams, Jess},
  title = {Linear Systems and Eigenvalue Problems: Open Questions from a {Simons} Workshop},
  year = {2026},
  howpublished = {arXiv:2602.05394v3},
  url = {https://arxiv.org/abs/2602.05394v3}
}

\clearpage
\appendix
\renewcommand{\thesection}{SM\arabic{section}}
\section*{Supplementary Material}
\section{Exact checks of the two-endpoint trace construction}

Direct rational inversion checks the three load bounds on the triangle
and four-cycle from the paper and on negative cycles of lengths five
through twelve, with and without an exterior vertex. Positive congruence
makes the eight exterior cases non-diagonally-dominant. For each of the
18 matrices and common precisions $1$ and $2/3$, both the noisy and
noiseless trace reversals are strict. The finite-load interval
contains each noisy cycle contrast, and the calculated noiseless
contrast agrees with the two-by-two formula. The ten strictly diagonally
dominant inputs retain that property after diagonal loading.

For the unbalanced $Q=2I+\mathbf 1\mathbf 1^{\mathsf T}$, the original
noiseless contrasts are $1/12$ and $1/30$. With unit precision and
baseline $(11,11,0)$, the four noisy trace losses are $277/559$,
$49/100$, $49/100$, and $78/161$, giving contrast $-1/4499950$.
To find the minimum unit-precision baseline for any strict reversal,
enumerate all $1771$ nonnegative integer triples summing to at most $20$.
The triangle is invariant under coordinate permutations, so it suffices
to test the pair $1,2$. At a baseline $d$, compute the trace by setting
$x_i=(2+d_i)^{-1}$ and using
$\sum_i x_i-\sum_i x_i^2/(1+\sum_i x_i)$ at the four corners.
All $1771$ contrasts are nonnegative. The same calculation at
$(9,12,0)$ gives $-343/5780941056$.

An exterior-load example uses $Q=D_0 A_0 D_0$ with
\[
 D_0=\diag(1,1,1,41,2),\qquad
 A_0=\begin{pmatrix}
 3&1&1&1/4&-1/8\\
 1&3&1&-1/4&1/3\\
 1&1&3&1/6&1/4\\
 1/4&-1/4&1/6&2&-1/2\\
 -1/8&1/3&1/4&-1/2&3
 \end{pmatrix}.
\]
Here and below, $\diag$ denotes a diagonal matrix. The matrix $A_0$ is
strictly diagonally dominant with positive diagonals. The congruence
$Q$ is positive definite and fails diagonal dominance. Take the cycle
$1,2,3$, endpoints $1,2$, $h=3/7$, $T=9/7$, and $t=27$.
The proof's sufficient grid load on each exterior coordinate is
$356518007250/7$. For the stated $T$ and $t$, the first common exterior
grid load giving a negative contrast is $19069h$, with contrast
approximately $-1.565\cdot10^{-15}$. An exact check of all $19069$
smaller grid loads gives nonnegative contrasts. The sufficient load
is more than six million times this first successful load.

Direct inversion also verifies the one-shot trace formula on the
triangle and the relative-excess formula for a finite member of the
sharp margin family.

\section{Finite-noise bounds and the greedy example}

For posterior covariance $C$ and a nonempty bundle $\mathcal B$ of
common-precision actions, let $H$ have columns $\sqrt h\,e_i$.
This representation allows repeated coordinates. Scaling each measurement
to unit noise variance gives the conditional covariance
$V=I+H^{\mathsf T}CH$. Let $D_V=\diag(V)$ and $R=D_V^{-1/2}VD_V^{-1/2}$.
For weights $w\ge0$, put $Z=\diag(w)^{1/2}CHD_V^{-1/2}$. The joint
gain $g(\mathcal B)$ is $\operatorname{tr}(R^{-1}Z^{\mathsf T}Z)$
and the singleton sum is $\operatorname{tr}(Z^{\mathsf T}Z)$. Thus their
singleton-to-joint ratio is at least $\lambda_{\min}(R)$
\cite[Lemma~13]{daskempe18}. Since $R\succeq D_V^{-1}$ and
$C\preceq Q^{-1}$, the ratio is at least $(1+\eta)^{-1}$ with
$\eta=h\max_i(Q^{-1})_{ii}$ over eligible coordinates. This refines
the prior-variance estimate of \cite[Claim~10]{harshaw} by using the
variances of eligible coordinates. The bound tends to one as
$\eta\to0$.

For a pair, $R$ has eigenvalues $1\pm|\rho|$, where $\rho$ is the
conditional correlation of the two observations. For a positive
singleton sum this gives
\[
 \frac{(g(\{1,2\})-g_1-g_2)_+}{g_1+g_2}
 \le \frac{|\rho|}{1-|\rho|},
 \qquad (x)_+=\max\{x,0\}.
\]
For the loaded triangle at $(11,11,0)$ with unit precision and
$w=\mathbf 1$, the left side is about $2.0\cdot10^{-5}$.

For unweighted reduction and each $0<|\rho|<1$, the bound is sharp
even with three state coordinates and unit observation precision.
By sign symmetry take $\rho>0$, choose $\sigma>\rho/(1-\rho)$, put
$\chi=(1+\sigma)\rho$, and use the covariance
\[
 C_\ell=\begin{pmatrix}
 \sigma&\chi&\ell\\ \chi&\sigma&-\ell\\
 \ell&-\ell&1+2\ell^2/(\sigma-\chi)
 \end{pmatrix}.
\]
The last Schur complement is $1$, so $C_\ell\succ0$. Observe coordinates
$1,2$. The two singleton gains are equal, and the ratio of the
off-diagonal to the diagonal of $Z^{\mathsf T}Z$ is
$(2\sigma\chi-\ell^2)/(\sigma^2+\chi^2+\ell^2)\to-1$ as $\ell\to\infty$.
Dividing $Z^{\mathsf T}Z$ by its trace gives a matrix tending to the
projection onto the eigenvector of $R$ with eigenvalue $1-\rho$.
The joint gain divided by the singleton sum tends to $(1-\rho)^{-1}$.
With only $1,2$ eligible and $h=1$, choosing $\sigma=\eta$ and then
taking $\rho\uparrow\eta/(1+\eta)$ after the $\ell$ limit also
approaches the prior-variance bound.

Add an independent fourth coordinate of variance $\nu$ with gain
$g_4=\nu^2/(1+\nu)=2g$, where $g=g_1=g_2$. Allow one unit-precision
action at each of $1,2,4$. The trace still includes coordinate $3$.
With budget two, greedy selects $4$ then $1$ or $2$, gaining $3g$.
The optimal reduction is $\max\{3g,g(\{1,2\})\}$. The greedy fraction
is at most $3g/g(\{1,2\})$, which tends to $3(1-\rho)/2$ as
$\ell\to\infty$ and can be arbitrarily small as $\rho\uparrow1$.

For the correlated pair in the greedy example,
take $\rho=99/100$, $\sigma=100$, $\ell=1000$, and an independent
fourth coordinate of variance $20000$. Its gain $g_4$ is about $1.9803g$.
For any $g<g_4\le 2g$, greedy chooses action $4$ first and then gains
$g+g_4\le 3g$ in total. The limiting construction uses $g_4=2g$.
Here the joint pair gain exceeds $97$ times the singleton sum, so the
optimal pair is $\{1,2\}$. Greedy obtains about $1.52\%$ of the optimal
reduction from the prior trace. The remaining posterior trace is about
$0.985\%$ larger than the optimum. The variance of the ineligible
third coordinate in the prior is $200{,}000{,}001$.

\section{Triangle excess and the exterior-load certificate}

Fix a positive definite posterior covariance $C$ and two coordinates
$j,k$. Put $c=C_{jk}$, $a=C_{jj}+\nu$, and $b=C_{kk}+\nu$ for common
observation noise variance $\nu\ge0$. Let $u_j$ and $u_k$ be the
squared Euclidean norms of columns $j,k$ of $C$, and let $v_{jk}$ be
their inner product. The singleton sum is $u_j/a+u_k/b$. Inverting the two-by-two
measurement covariance gives the signed relative excess
\begin{equation}
 r(\nu)=
 \frac{c^2-2cv_{jk}\,ab/(bu_j+au_k)}{ab-c^2}.
 \label{eq:relative-excess}
\end{equation}
The positive part of $r(\nu)$ is nonincreasing in $\nu$.
If $cv_{jk}\ge0$, the numerator is nonincreasing because
$ab/(bu_j+au_k)=1/(u_j/a+u_k/b)$ is increasing, and the denominator is
positive and increasing. If $cv_{jk}<0$, the expression is a sum of two
nonnegative nonincreasing terms, $c^2/(ab-c^2)$ and
$(-2cv_{jk})/[(bu_j+au_k)(1-c^2/(ab))]$. Thus for each baseline the supremum
occurs at the noiseless-action limit.

For the triangle, let $t_0=3+d_3$, $p=1-1/t_0$,
$\kappa=1/(t_0^2+1)$, and let $x,y$ be the two endpoint Schur diagonals.
The path contributes a constant to the four noiseless losses. The
endpoint trace weight has equal diagonals and its off-diagonal divided
by either diagonal is $\kappa$. The two-endpoint trace formula gives
the signed excess for noiseless actions as
\[
 \frac{2\kappa pxy-p^2(x+y)}
 {(xy+p^2)(x+y)-4\kappa pxy}.
\]
At fixed $xy$, increasing $x+y$ reduces the numerator and increases the
positive denominator. The positive excess is therefore maximized when
$x=y$. This choice respects the common lower bound $x,y\ge3-1/t_0$.
Writing $x=y=ps$ gives $(\kappa s-1)/(s^2-2\kappa s+1)$.
On $s>1/\kappa$, differentiation gives a maximum at
$s=(1+\sqrt{1-\kappa^2})/\kappa$, with value
$(1/\sqrt{1-\kappa^2}-1)/2$. Since $\kappa\le1/10$, the largest value
is $(10/\sqrt{99}-1)/2$, attained in the noiseless-action limit at
$t_0=3$ and $s=10+\sqrt{99}$. The required baseline loads
$d_1=d_2=(2/3)(10+\sqrt{99})-8/3$ are positive. This argument takes the
baseline loads as arbitrary nonnegative real numbers and varies the
common precision of the two added actions.

\paragraph{Exterior-load certificate}
Use the cycle notation of the manuscript. Let $a_0=P_{jj}+t$ and
$b_0=P_{kk}+t$ be the two baseline endpoint diagonals, and
$a_1=a_0+h$, $b_1=b_0+h$. For $i=0,1$, put
\[
 \theta_i=\frac{p^2}{a_i b_i},\qquad
 \zeta_i=\frac{p}{z}\left(\frac{u}{a_i}+\frac{v}{b_i}\right),
 \qquad \Omega=\frac{h^2}{a_0b_0a_1b_1}.
\]
The negative mixed trace derivative is
$2pz(ab)^{-2}(1+\theta-\zeta)/(1-\theta)^3$ at running diagonals
$a,b$, where $\theta=p^2/(ab)$ and $\zeta=(p/z)(u/a+v/b)$.
Both decrease with $a,b$, and the endpoint load gives $\zeta_0<1$.
Since $\int_0^h\!\int_0^h (ab)^{-2}\,dy\,dx=\Omega$, integrating over
the increment square yields
\[
 \frac{1+\theta_1-\zeta_0}{(1-\theta_1)^3}
 \ \le\ \frac{-\Delta_\Gamma}{2pz\Omega}
 \ \le\ \frac{1+\theta_0-\zeta_1}{(1-\theta_0)^3}.
\]
The left bound is positive. It provides a lower bound for
$-\Delta_\Gamma$ in the sufficient exterior load. For the loaded
triangle at $(11,11,0)$ the interval for $-\Delta_\Gamma$ is contained
in $[9.8\cdot10^{-8},3.5\cdot10^{-7}]$. With the other parameters fixed,
the bounds give $-\Delta_\Gamma=2pzh^2/t^4+O(t^{-5})$.
At the triangle's endpoint load $t=11$, the leading term is about 46
times the exact magnitude because the numerator of the mixed
derivative nearly cancels.

\section{Signed-pattern and Colbrook controls}

The following exact checks verify sufficiency and use a separate
three-anchor construction for the nonbalanced target-specific cases
and diagonal congruence for the noiseless cases. Section~SM1 checks
the two-endpoint construction.
The two rational arithmetic methods use direct principal inverses and
fraction-free determinant ratios. Each checks all ternary off-diagonal
patterns on one to four labeled vertices, using its own strictly
diagonally dominant realizations and load schedules. The larger cases
use weighted cycles of lengths five to twelve, with both sign products
and with or without an exterior vertex. Both methods verify balance by
exhaustive signatures. For each balanced case they test all triple
products at three baselines and all noiseless trace contrasts. For each
nonbalanced case they find a strict unit-precision target reversal
and a noiseless trace reversal after diagonal congruence. The direct
method also uses a positive anchor load.

\begin{table}[htbp]
\centering
\caption{Counts per implementation in the signed support controls.}
\begin{tabular}{@{}lrrrr@{}}
\hline
Family & Balanced & Nonbalanced & Products & Trace contrasts\\
\hline
Orders 1--4 & 420 & 340 & 77,394 & 9,573\\
Cycles of lengths 5--12 & 16 & 16 & 42,120 & 388,976\\
\hline
\end{tabular}
\end{table}

\begin{samepage}
Other controls cover a mixed-sign tree, independent coordinates, and
Colbrook's strict example \cite[Proposition~4.3]{colbrook}. For
\[
 Q=L^\sharp+I=
 \begin{pmatrix}5&1&-2\\1&5&-2\\-2&-2&6\end{pmatrix},
\]
both algorithms obtain the following exact conditional losses.
\[
\begin{array}{c|rrrr}
 A&\varnothing&\{1\}&\{2\}&\{1,2\}\\
 \hline
 E_Q(A)&19/28&11/26&11/26&1/6
\end{array}
\qquad
\Delta_{1,2}E_Q(\varnothing)=-1/1092 .
\]
\end{samepage}

\section{The four-cycle away from the scalar ray}

For the signed four-cycle $Q$ in the manuscript, the marginal precision
on coordinates $1,2,3$ is
\[
 P=\begin{pmatrix}
 8/3&-1&1/3\\ -1&3&-1\\ 1/3&-1&8/3
 \end{pmatrix}.
\]
Loading the full model by $(T,T,T,0)$ leaves covariance
$(P+TI)^{-1}$ on these coordinates. The entries for $12,23,13$ have
cofactor numerators $T+7/3,T+7/3,-T/3$, with a common positive
denominator. Their triple product is negative for $T>0$.

At zero load $C_{13}=0$, so measuring coordinate $3$ gives zero
reduction in the variance at coordinate $1$. After a unit-precision
measurement of coordinate $2$, the rank-one update gives
$C'_{13}=-1/70$ and $C'_{33}=29/70$. A subsequent unit-precision
measurement of coordinate $3$ gives a gain of $1/6930$ at target $1$.

\section{Existence via edge subdivision}

Start with the shifted triangle in Colbrook's Proposition~4.3
\cite{colbrook}. For any edge $rs$ of a positive definite cycle matrix
$Q$, choose a vector $v$ supported on $r,s$ with
$v_rv_s=-Q_{rs}$. For $\tau>0$, form
\[
 Q_\tau=
 \begin{pmatrix}
 Q+vv^{\mathsf T}&\sqrt{\tau}\,v\\
 \sqrt{\tau}\,v^{\mathsf T}&\tau
 \end{pmatrix}.
\]
The new precision is positive definite and its graph subdivides the
edge $rs$. The product of the two new edge signs equals the sign of
the old edge under the manuscript's convention. After conditioning
on any set of old vertices, let $U$ be the retained old indices.
Eliminating the new vertex gives $Q[U,U]$ and adds
$(1+v_U^{\mathsf T}Q[U,U]^{-1}v_U)/\tau$ to its inverse trace.
Thus the four-point contrast tends to the old one as $\tau\to\infty$.
At each subdivision a finite $\tau$ preserves the strict violation.

To realize a prescribed nonbalanced support, use a shortest negative
cycle so that it has no chord. Switch the constructed cycle to the
prescribed signing. The other off-diagonal entries may be assigned
arbitrarily with their prescribed signs and sufficiently large
exterior diagonal entries ensure positive definiteness by a Schur
complement. Conditioning on the exterior recovers the cycle witness.

\end{document}